\documentclass[10pt]{amsart}
\usepackage{amsthm}
\usepackage{graphicx}
\usepackage{amssymb}
\usepackage{color}
\usepackage{tikz}
\usepackage{amsmath}
\usepackage{hyperref}
\usepackage{float}
\usepackage{enumerate}
\usepackage{tikz-cd}

\newtheorem{theorem}{Theorem}[section]
\newtheorem{definition}[theorem]{Definition}

\newtheorem{lemma}[theorem]{Lemma}

\newtheorem{proposition}[theorem]{Proposition}
\newtheorem{corollary}[theorem]{Corollary}

\title{Convexity of entropy and Ricci lower bound in K\"ahler geometry}

\begin{document}

\author{Ziyi Fang and Kewei Zhang}
\address{School of Mathematical Sciences, Beijing Normal University, Beijing 100871, China}
\email{ziyifang0211@163.com, kwzhang@bnu.edu.cn}

\begin{abstract}
Let \((X,\omega)\) be a compact Kähler manifold. We show that \(\mathrm{Ric}(\omega) \geq \kappa\omega\) for some \(\kappa \in \mathbb{R}\) if and only if \(\mathrm{Ent} -\kappa(I - J)\) is convex along every finite energy geodesic in \(\mathcal{E}^1(X,\omega)\), thus giving a new interpretation of Ricci lower bound in K\"ahler geometry.
\end{abstract}

\maketitle

\setcounter{tocdepth}{1}

\tableofcontents

\section{Introduction}

 In Riemannian geometry, we say that the Ricci curvature of a manifold \((M,g)\) is bounded below if \(\mathrm{Ric}_g(\xi, \xi) \ge \kappa|\xi|_g^2\) for all \(\xi \in TM\). This classical definition depends heavily on the smooth structure of the underlying manifold and does not directly extend to non-smooth metric measure spaces.

Using the viewpoint of optimal transport, von Renesse--Sturm \cite{RenSt05} gave an alternative characterization of Ricci lower bound: $\operatorname{Ric}\geq\kappa$ is equivalent to the $\kappa$-convexity of the entropy $\operatorname{Ent}$ along $L^2$-Wasserstein geodesics joining probability measures, which turns a differential geometric condition into a convexity condition that only needs a distance and a measure. This viewpoint was subsequently used to study Ricci curvature lower bounds on singular metric measure spaces; see, for example, Lott--Villani \cite{LV09}.

As Kähler geometers, we would like to have a version of von Renesse--Sturm's theorem that reflects the K\"ahler structure. This paper gives such a result.

We begin by recalling some basic notions in K\"ahler geometry. 
Let \((X,\omega)\) be an \(n\)-dimensional compact Kähler manifold, and let us denote its volume by \(V = \int_X \omega^n\). Its space of Kähler potentials is
\[
\mathcal{H}_\omega := \{u \in C^\infty(X, \mathbb{R}) : \omega_u := \omega + \sqrt{-1}\partial\bar{\partial}u > 0\}.
\]
If \(u \in \mathcal{H}_\omega\) and \(\xi\) is a tangent vector to \(\mathcal{H}_\omega\) at \(u\), then the \(L^1\)-norm of \(\xi\) is defined as \cite{Dar15}
\[
\|\xi\|_u := \frac{1}{V} \int_X |\xi| \omega_u^n.
\]
It induces a $d_1$-distance on \(\mathcal{H}_\omega\). The completion of \(\mathcal{H}_\omega\) with respect to \(d_1\) is denoted by \(\mathcal{E}^1(X,\omega)\). Any two points in $\mathcal E^1$ can be joined by a distinguished geodesic segment that solves certain homogeneous complex Monge--Amp\`ere equations, and we call these segments \emph{finite energy geodesics}. For more details, we refer to \cite{Dar15, Dar17}.

The main purpose of this paper is to show that the Ricci curvature of \(X\) is bounded below if and only if a certain functional defined on \(\mathcal{E}^1(X,\omega)\) is geodesically convex. For any \(u \in \mathcal{H}_\omega\), we have the following energy functionals
\[
E(u) := \frac{1}{(n+1)V} \sum_{j=0}^{n} \int_X u \, \omega_u^j \wedge \omega^{n-j},
\]
\[
I(u) := \frac{1}{V} \int_X u \, (\omega^n - \omega_u^n), \qquad J(u) := \frac{1}{V} \int_X u \, \omega^n - E(u).
\]
Let \(\chi\) be a smooth closed real \((1,1)\)-form and put
\[
\bar{\chi} := \frac{n}{V} \int_X \chi \wedge \omega^{n-1}, \qquad \mathcal{J}_\chi(u) := \frac{1}{V} \sum_{j=0}^{n-1} \int_X u \, \chi \wedge \omega_u^j \wedge \omega^{n-1-j} - \bar{\chi} E(u).
\]
If we take \(\chi\) to be the K\"ahler form \(\omega\), then integration by parts gives us
\begin{equation}
    \label{eq:J-omega}
    \mathcal{J}_\omega(u) = I(u) - J(u).
\end{equation}
The Mabuchi K-energy is defined by
\[
K(u) := \operatorname{Ent}(u) + \mathcal{J}_{-\operatorname{Ric}(\omega)}(u),
\]
where
$
\operatorname{Ent}(u) := \frac{1}{V} \int_X \log \frac{\omega_u^n}{\omega^n} \omega_u^n
$
is the entropy of \(\omega_u^n\) with respect to \(\omega^n\). The \(\chi\)-twisted K-energy is
\[
K_\chi(u) := K(u) + \mathcal{J}_\chi(u) = \operatorname{Ent}(u) + \mathcal{J}_{\chi-\operatorname{Ric}(\omega)}(u).
\]
The second equality in the equation above comes from the fact that \(\mathcal{J}_\chi\) is linear in \(\chi\).
If \(\chi = \operatorname{Ric}(\omega) - \kappa\omega\) for some \(\kappa \in \mathbb{R}\), equation \eqref{eq:J-omega} gives
\[
K_{\operatorname{Ric}(\omega)-\kappa\omega}(u) = \operatorname{Ent}(u) - \kappa(I - J)(u) .
\]
For simplicity, we set
\[
F_\kappa(u):=\operatorname{Ent}(u) - \kappa(I - J)(u).
\]
We are going to use the geodesic convexity of this functional to equivalently characterize the fact that the Ricci curvature of \(X\) is bounded below.
By \cite{BDL17}, all the energy functionals introduced above extend to \(\mathcal{E}^1(X, \omega)\).

Next, let us state our main theorem.
\begin{theorem}
\label{thm:main-1}
 For any compact Kähler manifold \((X,\omega)\) and \(\kappa \in \mathbb{R}\), the following are equivalent:
    \begin{enumerate}
        \item[(i)] \(\operatorname{Ric}(\omega) \geq \kappa\omega\) on $X$;
        \item[(ii)] the functional
        $
        F_\kappa
        $
        is convex along every finite energy geodesic in \(\mathcal{E}^1(X,\omega)\).
    \end{enumerate}
\end{theorem}

In particular, we have that
\begin{equation*}
    \operatorname{Ric}(\omega) \geq 0\Leftrightarrow \operatorname{Ent}\text{ is convex on }\mathcal{E}^1(X,\omega),
\end{equation*}
a result of its own interest. We refer to \S\ref{sec:app} for more applications.

Theorem \ref{thm:main-1} actually follows from the following more general result.
\begin{theorem}
\label{thm:main-2}
    Let \(\chi\) be a smooth closed real \((1,1)\)-form on \(X\). Then \(\chi \geq 0\) if and only if the \(\chi\)-twisted K-energy \(K_\chi\) is convex along every finite energy geodesic in \(\mathcal{E}^1(X,\omega)\).
\end{theorem}
That \(\chi \geq 0\) implies the geodesic convexity of \(K_\chi\) is due to \cite[Theorem 1.2]{BDL17}. What we really contribute in this work is  to show that the converse is also true.
\hfill\\

\textbf{Acknowledgments and use of AI.} We are grateful to J. Chu for helpful discussions on possible approaches to prove the main theorem back in 2025. At that time we were stuck in constructing the cut-off functions needed in the proof of Proposition \ref{prop:not-semipositive}. During a discussion with ChatGPT 5.6 in July 2026, AI suggested the right functions and settled our problem. After checking the correctness of AI's construction, we wrote up this entire paper by ourselves.

We are supported by Scientific Research Innovation Capability Support Project for Young Faculty SRICSPYF-ZY2025169, and by NSFC grants 12571060, 12271038 and 12271040.
\hfill\\

\section{The Hessian formula of twisted K-energy}

Let \((X,\omega)\) be a compact Kähler manifold and \(\mathcal{H}_\omega\) be its space of Kähler potentials. On \(\mathcal{H}_\omega\), we have a natural Riemannian metric \cite{Mab87}.
\[
\langle \phi, \psi \rangle_u = \frac{1}{\operatorname{Vol}(X)} \int_X \phi \psi \omega_u^n, \quad u \in \mathcal{H}_\omega, \ \phi,\psi \in T_u\mathcal{H}_\omega.
\]
A curve \(u_t\in \mathcal{H}_\omega\) is a Mabuchi geodesic if 
\begin{equation}
\label{eq:mabuchi-geodesic}
    \ddot{u}_t - |\partial \dot{u}_t|_t^2 = \ddot{u}_t - g_t^{j\bar{k}} \partial_j \dot{u}_t \partial_{\bar{k}} \dot{u}_t = 0,
\end{equation}
where the dots mean \(t\)-derivatives and \(g_t\) is the metric \(\omega + \sqrt{-1}\partial\bar{\partial}u_t\). In fact, in this case, Mabuchi geodesics are exactly the finite energy geodesics from the introduction \cite{Dar15}. The geodesic convexity of \(K_\chi\) is closely related to its Hessian formula with respect to the Mabuchi Riemannian geometry. We recall the following well-known Hessian formula for \(K_\chi\) and record its proof for completeness.
\begin{proposition}
\label{prop:hessian-K}
Suppose \(u \in \mathcal{H}_\omega\) and \(f \in T_u\mathcal{H}_\omega = C^\infty(X, \mathbb{R})\). We have the following formula for the Hessian of  \(K_\chi\) with respect to the Mabuchi Riemannian metric:
\begin{equation}
\label{eq:Hessian}
 \nabla^2 K_\chi(u)(f, f)= \frac{1}{V} \int_X \left[ |\bar{\partial}\nabla^{1,0}_{\omega_{u}} f|^2_{\omega_{u}} + \chi(\nabla^{1,0}_{\omega_{u}} f, \overline{\nabla^{1,0}_{\omega_{u}} f}) \right]{\omega_{u}}^n.
\end{equation}
More explicitly, in local holomorphic coordinates \((z^1, \dots, z^n)\), writing
$$
\omega_{u} = \sqrt{-1}g_{i\bar{j}} dz^i \wedge d\bar{z}^j, \qquad \chi = \sqrt{-1}\chi_{i\bar{j}} dz^i \wedge d\bar{z}^j,
$$
the integrand is given by
$$
\chi \left( \nabla^{1,0}_{\omega_{u}} f, \overline{\nabla^{1,0}_{\omega_{u}} f} \right) = \chi_{i\bar{j}} g^{i\bar{k}} g^{l\bar{j}} \frac{\partial f}{\partial \bar{z}^k} \frac{\partial f}{\partial z^l}, \quad
\left| \bar{\partial} \nabla^{1,0}_{\omega_{u}} f \right|^2_{\omega_{u}} = g^{i\bar{j}} g^{k\bar{l}} (\nabla_i \nabla_k f) (\nabla_{\bar{j}} \nabla_{\bar{l}} f),
$$
where \((g^{i\bar{j}})\) is the inverse matrix of \((g_{i\bar{j}})\) and all covariant derivatives are taken with respect to \(\omega_{u}\) .
\end{proposition}

\begin{proof}
Take a Mabuchi geodesic \(u_t \in \mathcal{H}_\omega \) such that its initial point is \(u\) and its initial velocity is \(f\), that is, \(u_0 = u\) and \(\dot{u}_0 = f\). Then, we have
$$
\nabla^2 K_\chi(u_t)(\dot{u}_t, \dot{u}_t)=\frac{d^2}{dt^2} K_\chi(u_t)-dK_\chi(u_t)(\nabla_{\dot{u}_t} \dot{u}_t). 
$$
Here, \(\nabla\) is the Levi-Civita connection for the Mabuchi Riemannian metric. So,  \(\nabla_{\dot{u}_t} \dot{u}_t = 0\). When \(t = 0\), we get
\begin{equation}
\label{eq:Hess-0}
    \nabla^2 K_\chi(u)(f, f)= \left. \frac{d^2}{dt^2} K_\chi(u_t) \right|_{t=0}.
\end{equation}
Let us recall the definition of \(K_\chi\): $K_\chi=K+\mathcal{J}_\chi$. One has the following standard formula (see e.g. \cite[Proposition~4.27]{Sze14})
\begin{equation}
\label{eq:Hess-1}
    \frac{d^2}{dt^2} K(u_t) = \frac{1}{V} \int_X \left| \bar{\partial} \nabla^{1,0}_{\omega_{u_t}} \dot{u}_t \right|^2_{\omega_{u_t}} \omega_{u_t}^n. 
\end{equation}
From the definition, a direct calculation gives
$$
\frac{d^2}{dt^2} E(u_t) = \frac{1}{V} \int_X (\ddot{u}_t - |\partial \dot{u}_t|^2_{\omega_{u_t}}) \omega_{u_t}^n = 0.
$$
Therefore,
\begin{equation}
\label{eq:J-chi-second-derivative}
\begin{aligned}
\frac{d^2}{dt^2} J_\chi(u_t) &= \frac{d^2}{dt^2} \left( \dfrac{1}{V} \sum_{j=0}^{n-1} \int_X u_t \chi \wedge \omega_{u_t}^j \wedge \omega^{n-1-j} \right)  \\
&= \frac{n}{V} \int_X \ddot{u}_t \chi \wedge \omega_{u_t}^{n-1} - \frac{n(n-1)}{V} \int_X \sqrt{-1} \partial \dot{u}_t \wedge \bar{\partial} \dot{u}_t \wedge \chi \wedge \omega_{u_t}^{n-2}.
\end{aligned}
\end{equation}
We compute in local coordinates at a point where $\omega_{u_t}$ is the identity and $\chi$
is diagonal. Then
\[
n\chi \wedge \omega_{u_t}^{n-1} = (\operatorname{tr}_{\omega_{u_t}} \chi)\omega_{u_t}^n ,
\]
$$
n(n-1)\sqrt{-1} \partial \dot{u}_t \wedge \bar{\partial}\dot{u}_t \wedge \chi \wedge \omega_{u_t}^{n-2} = \left[ (\operatorname{tr}_{\omega_{u_t}} \chi) |\partial \dot{u}_t|^2_{\omega_{u_t}} - \chi(\nabla^{1,0}_{\omega_{u_t}}\dot{u}_t, \overline{\nabla^{1,0}_{\omega_{u_t}}\dot{u}_t}) \right] \omega_{u_t}^n.
$$
Substituting them back into \eqref{eq:J-chi-second-derivative} and using the geodesic equation \eqref{eq:mabuchi-geodesic}, we get 
\begin{equation}
\label{eq:Hess-2}
    \frac{d^2}{dt^2} \mathcal{J}_\chi(u_t) = \frac{1}{V} \int_X \chi \left( \nabla^{1,0}_{\omega_{u_t}} \dot{u}_t, \overline{\nabla^{1,0}_{\omega_{u_t}} \dot{u}_t} \right) \omega_{u_t}^n.
\end{equation}
Finally, combining \eqref{eq:Hess-0}, \eqref{eq:Hess-1}, and \eqref{eq:Hess-2} gives us \eqref{eq:Hessian}.
\end{proof}

\section{ From geodesic convexity to Hessian inequality}

Our goal is to deduce that \(\chi\) is semipositive by starting from the fact that \(K_\chi\) is geodesically convex on \(\mathcal{E}^1(X,\omega)\). To do this, we need to translate the geodesic convexity of \(K_\chi\) into a computable quantity. The next result will be needed.
\begin{proposition}
(\cite[Theorem~1.7]{CFH20})
Let \((M, \omega_0)\) be a compact  Kähler manifold and let \(k > 4\), \(0 < \sigma < \min\{\frac{1}{4}, \frac{k-4}{4}\}\). There exists \(\varepsilon = \varepsilon(M, \omega_0, k, \sigma) > 0\) such that if \(\varphi_0, \varphi_1 \in C^k(M; \mathbb{R})\) satisfy \(\|\varphi_0\|_{C^k} + \|\varphi_1\|_{C^k} < \varepsilon\), then there exists a Mabuchi geodesic \(\varphi_t\) connecting \(\varphi_0\) and \(\varphi_1\), with
$$
\varphi \in C^{k-\sigma}([0, 1] \times M; \mathbb{R}),
$$
and
$$
\|\varphi\|_{C^{k-\sigma}([0, 1] \times M)} \le C(M, \omega_0, k, \sigma) \left( \|\varphi_0\|_{C^k} + \|\varphi_1\|_{C^k} \right).
$$
Here, $\|\varphi_0\|_{C^k}$,$\|\varphi_1\|_{C^k}$ and $\|\varphi\|_{C^{k-\sigma}([0, 1] \times M)}$ all refer to the usual H\"{o}lder norms.
\end{proposition}
We now use the preceding proposition to derive the following lemma.
\begin{lemma}
\label{lem:hessian-ineq}
If \(K_\chi\) is convex along every finite energy geodesic in \(\mathcal{E}^1(X,\omega)\), then we have
$$
\nabla^2 K_\chi(u)(f, f) \geq 0
$$
for any  \(u \in \mathcal{H}_\omega\) and \(f \in T_u\mathcal{H}_\omega = C^\infty(X, \mathbb{R})\).
\end{lemma}
\begin{proof}
Choose \(k = 1000\) and \(0 < \sigma < 1/4\), and set \(r := k - \sigma \). For sufficiently small $s>0$, we apply the previous proposition with background metric \(\omega_{u}\) and endpoints \(0\) and \(sf\). Thus, we obtain a Mabuchi geodesic \(v_s(t)\) for \(0 \leq t \leq 1\), satisfying
\begin{equation}
\label{eq:mabuchi-geodesic-properties}
    v_s(0) = 0, \qquad v_s(1) = sf, \qquad \|v_s\|_{C^r([0,1] \times X)} \leq Cs.
\end{equation}
Here \(C\) depends on \(X, u, f, k, \sigma\), but is independent of \(s\). By the geodesic equation \eqref{eq:mabuchi-geodesic} and \eqref{eq:mabuchi-geodesic-properties}, we get
\begin{equation}
\label{eq:combined-estimate}
    \ddot{v}_s(t) = |\partial \dot{v}_s(t)|^2_{\omega_{u} + \sqrt{-1}\partial\bar{\partial} v_s(t)} = O(s^2) \text{ in } C^{r-2} \quad \text{that is} \quad \|\ddot{v}_s(t)\|_{C^{r-2}} \leq C s^2.
\end{equation}
Taylor's formula with integral remainder therefore gives
$$
sf = v_s(1) - v_s(0) = \dot{v}_s(0) + \int_0^1 (1 - t)\ddot{v}_s(t) \, dt
$$
Combining this with \eqref{eq:combined-estimate}, we have \(\| s^{-1}\dot{v}_s(0) - f \|_{C^{r-2}} \leq Cs\), and hence
\begin{equation}
\label{eq:convergence-in-C}
    s^{-1}\dot{v}_s(0) \longrightarrow f \quad \text{in } C^{r-2}.
\end{equation}
Set $u_s(t):=u+v_s(t)$. Then $u_s(t)$ is a Mabuchi
geodesic with $u_s(0)=u$ and $\dot{u}_s(0)=\dot{v}_s(0)$.
Since $t\mapsto K_\chi(u_s(t))$ is convex on $[0,1]$,
we have
$$
\nabla^2 K_\chi(u)(\dot{v}_s(0), \dot{v}_s(0))=\nabla^2 K_\chi(u_s(0))(\dot{u}_s(0), \dot{u}_s(0))=\left. \frac{d^2}{dt^2} K_\chi(u_s(t)) \right|_{t=0}\geq 0.
$$
Dividing both sides of the inequality above by \(s^2\), combining this with \eqref{eq:convergence-in-C}, and letting \(s \to 0\), we complete the proof.
\end{proof}

\section{ Proof of the Main Theorem}
Now, we can finally prove our main result. The following proposition is the core of this paper.
\begin{proposition}
\label{prop:not-semipositive}
Let \(\chi\) be a smooth closed real \((1,1)\)-form. If \(\chi\) is not semipositive, then there exist a smooth K\"{a}hler  potential \(u \in \mathcal{H}_\omega\) and a smooth real function \(f\) such that
$$
\nabla^2 K_\chi(u)(f, f) < 0.
$$
\end{proposition}
We will first prove our main theorem using Lemma \ref{lem:hessian-ineq} and Proposition \ref{prop:not-semipositive}, and then immediately follow up with a detailed proof of Proposition \ref{prop:not-semipositive}.
\begin{proof}[Proof of Theorem \ref{thm:main-2}]
If \(\chi \geq 0\), then by \cite[Theorem~4.7]{BDL17}, we know that \(K_\chi\) is convex along every finite energy geodesic in \(\mathcal{E}^1(X,\omega)\). Conversely, if we now assume that \(K_\chi\) is geodesically convex on \(\mathcal{E}^1(X,\omega)\), then by Lemma \ref{lem:hessian-ineq}, we have \(\nabla^2 K_\chi(u)(f, f) \geq 0\) for any smooth K\"{a}hler potential \(u\) and any smooth real function \(f\). Now, suppose \(\chi\) is not semipositive. Then by Proposition \ref{prop:not-semipositive}, there exist a smooth K\"{a}hler potential \(u\) and a smooth real function \(f\) such that \(\nabla^2 K_\chi(u)(f, f) < 0\). This gives a contradiction. Therefore, \(\chi \geq 0\), as asserted.
\end{proof}
\begin{proof}[Proof of Theorem \ref{thm:main-1}]
It suffices to apply Theorem \ref{thm:main-2} to \(\chi = \operatorname{Ric}(\omega) - \kappa\omega\).
\end{proof}
\begin{proof}[Proof of Proposition \ref{prop:not-semipositive}]
We will split this proof into two parts. In the first part, we will explicitly construct \(u\) and \(f\). In the second part, we will show that the corresponding Hessian formula can be negative.

\noindent \textbf{Part I\quad Construction of \(u\) and \(f.\)} 

Since \(\chi\) is not semipositive, there exist a point \(p \in X\) and a nonzero vector \(v \in T^{1,0}_p X\) such that \(\chi_p(v, \bar{v}) < 0\). We can choose local holomorphic coordinates \((z^1, \dots, z^n)\) centered at \(p\) such that \(v = \left. \frac{\partial}{\partial z^1} \right|_p\) and \(\omega = \sqrt{-1} \partial \bar{\partial} \varphi\). With this choice of coordinates, writing \(\chi = \sqrt{-1} \sum_{i,j} \chi_{i\bar{j}} dz^i \wedge d\bar{z}^j\), we have \(\chi_{1\bar{1}}(p) = \chi_p(v, \bar{v}) < 0\). Here is a basic fact to note: if \(h\) is a holomorphic function, then \(\bar{\partial} h = \partial \bar{h} = 0\). Thus, \(\sqrt{-1} \partial \bar{\partial} (h+\bar{h})=0\). With this in mind, we can further adjust the potential function \(\varphi\) so that
\begin{equation}
\label{eq:potential-normalization}
    \varphi(0) = 0, \quad \frac{\partial \varphi}{\partial z^i}(0) = 0, \quad \frac{\partial^2 \varphi}{\partial z^i \partial z^j}(0) = 0, \quad \text{for } 1 \le i, j \le n.
\end{equation}
Let \(C\) be the complex Hessian matrix of \(\varphi\) at \(0\), that is, \(C =(\frac{\partial^2 \varphi}{\partial z^i \partial \bar{z}^j}(0)).\) From \eqref{eq:potential-normalization}, we know that the real Hessian matrix of \(\varphi\) at \(0\) is
$$
D^2_{\mathbb{R}}\varphi(0) = 2 
\begin{pmatrix} 
\operatorname{Re} C & \operatorname{Im} C \\ 
-\operatorname{Im} C & \operatorname{Re} C 
\end{pmatrix}.
$$
Since \(C\) is positive definite, the above identity implies that \(D^2_{\mathbb{R}}\varphi(0)\) is also positive definite. By continuity, there are a coordinate ball \(B_R \subset \mathbb{C}^n\) centered at the origin and constants \(\lambda, c_*, C_* > 0\) such that on \(B_R\)
$$
\chi_{1\bar{1}} \leq -\lambda, \qquad 2c_* \operatorname{Id} \leq D^2_{\mathbb{R}}\varphi \leq C_* \operatorname{Id}.
$$
Put \(C^* := C_* + c_*\) and choose \(0 < r < (R/2)\sqrt{c_*/C^*}\). Take \(0 < r_0 < r\) and then \(L > 0\) small enough that \(r_+ := r_0 e^L < r\). Set \(r_- := r_0 e^{-L}\) and choose \(\rho > 0\) so that \(r_+^2 + 4\rho^2 < r^2\). With \(z' = (z^2, \dots, z^n)\) and \(B'_{2\rho}\) the ball of radius \(2\rho\) about \(0\) in \(\mathbb{C}^{n-1}\), this gives
$$
K := \{r_- \leq |z^1| \leq r_+\} \times \overline{B'_{2\rho}} \Subset B_r.
$$
When the dimension is \(n=1\), \(K\) is simply a closed annulus in the complex plane. Let \(\mathcal{C} := (-L, L) \times (\mathbb{R}/2\pi\mathbb{Z}) \times B'_{2\rho}\). In what follows, we will identify \(\mathcal{C}\) with \(\operatorname{Int} K\) via the map
$$
P : \mathcal{C}  \longrightarrow \operatorname{Int} K, \quad P(x,y,z') = (r_0 e^{x+\sqrt{-1}y}, z'),
$$
Let \(\zeta = \log(z^1/r_0) = x + \sqrt{-1}y\), then \(x = \log \frac{|z^1|}{r_0}\) and \(d\zeta = \frac{dz^1}{z^1}.\) Although \(\zeta\) is multivalued, \(x\) and \(d\zeta\) are single-valued, and \(y\) is periodic with period \(2\pi\). In these coordinates,
\begin{equation}
\label{eq:chi-bound-combined}
    \chi_{\zeta\bar{\zeta}} = |z^1|^2 \chi_{1\bar{1}}  \le  -\gamma, \qquad \gamma := \lambda r_-^2 > 0 \quad \text{on } \mathcal{C}.
\end{equation}
Set \(P_+ = (\frac{1}{4}L, \frac{3}{4}L)\). On \((0, L)\) take a smooth compactly supported cutoff with values in \([0, 1]\), equal to 1 on a neighborhood of \(\overline{P_+}\). Its odd extension is a function \(q \in C_c^\infty((-L, L))\) with \(|q| \le 1\) and \(q = -1\) on \(P_- := -P_+\). Set \(P'_+ = (\frac{1}{3}L, \frac{2}{3}L)\) and put \(P'_- := -P'_+\). Fix \(0 < \varepsilon < 1\) and \(A > 0\) for the moment. Choose \(\eta_+ \in C_c^\infty(P_+)\) such that \(0 \le \eta_+ \le 1\) and \(\eta_+ = 1\) on \(\overline{P'_+}\). Define the even cutoff \(\eta(x) := \eta_+(x) + \eta_+(-x)\). We now set \(a(x) := \varepsilon A + (1 - \varepsilon)A\eta(x)\). Then we have
$$
\varepsilon A \leq a \leq A, \qquad a = A \text{ on } P'_+ \cup P'_-, \qquad a = \varepsilon A \text{ on } \operatorname{supp} q'.
$$
Define
$$
F(x) := 2 \int_{-L}^{x} a(s)q(s) \, ds.
$$
Then
$$
F' = 2aq, \qquad F = 0 \text{ near } x = \pm L, \qquad |F| \le 4LA.
$$
Choose a real \(\theta \in C_c^\infty(B'_{2\rho})\) with \(0 \leq \theta \leq 1\) and \(\theta = 1\) on \(B'_\rho\). For \(n = 1\), \(\theta \) is understood to be $1$. Set
$$
f(z^1, z') := F(x)\theta(z'), \qquad x = \log(|z^1|/r_0).
$$
Since $
\operatorname{supp} f  \Subset \mathcal{C},
$
\(f\)  extends by zero to a smooth real-valued function on \(X\). Fix \(b > 0\) for the moment, and define a K\"{a}hler form on \(\mathcal{C}\) by 
$$
\beta := \sqrt{-1} a(x) \, d\zeta \wedge d\bar{\zeta} + \sqrt{-1} b \sum_{\mu=2}^n dz^\mu \wedge d\bar{z}^\mu.
$$
When \(n=1\), the sum of the \(n-1\) terms on the far right of the above equation naturally vanishes. Next, we extend \(\beta\) to a K\"{a}hler metric on the entire manifold \(X\) that lies in the same cohomology class as \(\omega\). Writing \(s = |z^1|^2\), we have \(x = \frac{1}{2}\log(s/r_0^2)\), and hence
$$
\beta = \sqrt{-1} c(|z^1|^2) dz^1 \wedge d\bar{z}^1 + \sqrt{-1} b \sum_{\mu=2}^n dz^\mu \wedge d\bar{z}^\mu,
$$
where 
$$
c(s) := \frac{a(\frac{1}{2}\log(s/r_0^2))}{s}, \qquad r_-^2 \le s \le r_+^2.
$$
We need to extend $c$ to a smooth positive function
on $[0,R^2)$ while preserving its prescribed values
on $[r_-^2,r_+^2]$.
Since $a=\varepsilon A$ near $x=\pm L$, we extend
$a$ smoothly to $\mathbb R$ by setting
$a(x)=\varepsilon A$ for $|x|\geq L$.
Choose a smooth cutoff function \(\phi: \mathbb{R} \to [0,1]\) such that \(\phi = 0\) on a neighborhood of \((-\infty, r_-^2/2]\) and \(\phi = 1\) on a neighborhood of \([3r_-^2/4, +\infty)\). Define 
$$
c(s) := 
\begin{cases} 
\frac{\varepsilon A}{r_-^2}, & 0 \le s \le \frac{r_-^2}{2}, \\[10pt]
(1 - \phi(s))\frac{\varepsilon A}{r_-^2} + \phi(s)\frac{a(\frac{1}{2}\log(s/r_0^2))}{s}, & \frac{r_-^2}{2} < s < \frac{3r_-^2}{4}, \\[10pt]
\frac{a(\frac{1}{2}\log(s/r_0^2))}{s}, & \frac{3r_-^2}{4} \le s < R^2.
\end{cases}
$$
By construction, we have \(0 < c(s) \leq \frac{2A}{r_-^2}\) for \(0 \leq s < R^2\). Define a radial function \(h(s)\) by
$$
h'(s) := \frac{1}{s} \int_0^s c(t) \, dt, \qquad h(0) = 0.
$$
Then
$
h'(s) + s h''(s) = (s h'(s))' = c(s).
$
Therefore
$
\psi(z) := h(|z^1|^2) + b \sum_{\mu=2}^n |z^\mu|^2
$
satisfies
$$
\sqrt{-1}\partial\bar{\partial} \psi = \sqrt{-1} c(|z^1|^2) dz^1 \wedge d\bar{z}^1 + \sqrt{-1} b \sum_{\mu=2}^n dz^\mu \wedge d\bar{z}^\mu.
$$
It is strictly plurisubharmonic because \(c > 0\) and \(b > 0\). In fact, it is simply the extension of \(\beta\) to the ball \(B_R\). Writing \(z^1 = x^1 + \sqrt{-1}y^1\), we obtain
$$
D^2_{\mathbb{R}} h(|z^1|^2) = 2h'(s)I_2 + 4h''(s) \begin{pmatrix} (x^1)^2 & x^1y^1 \\ x^1y^1 & (y^1)^2 \end{pmatrix}.
$$
Since the \(2 \times 2\) matrix on the right-hand side has determinant zero and trace \(s = (x^1)^2 + (y^1)^2\), its eigenvalues are \(0\) and \(s\).  Because \(0 < h'(s)  \le \frac{2A}{r_-^2}\) and \(s|h''(s)| = |c(s) - h'(s)| \leq \frac{2A}{r_-^2}\), we have
$
\| D_{\mathbb{R}}^2 \psi \| \leq 2|h'(s)| + 4s|h''(s)|+2b \leq \frac{12A}{r_-^2} + 2b.
$
We can make \(A\) and \(b\) sufficiently small so that \(\|D_{\mathbb{R}}^2 \psi\| \leq c_*\) on \(B_R\). Set \(d := \varphi - \psi\) on \(B_R\). Then
\begin{equation}
\label{eq:d-bounds-on-BR}
    d(0) = 0, \qquad D_{\mathbb{R}}d(0) = 0, \qquad c_* \operatorname{Id} \le D_{\mathbb{R}}^2 d \le C^* \operatorname{Id} \quad \text{on } B_R.
\end{equation}
Here, \(D_{\mathbb{R}}d(0)\) denotes the gradient of the function \(d\) at \(0\). For any \(z \in B_R\), define \(g(t) := d(tz)\) for \(t \in [0, 1]\). Then
$$
g(0) = d(0) = 0, \qquad g'(0) = D_{\mathbb{R}}d(0) \cdot z = 0.
$$
Here, \(z\) should be understood as a \(2n\)-dimensional real vector, and \(g'(0)\) is the inner product of \(z\) and \(D_{\mathbb{R}}d(0)\). Taylor's formula with integral remainder therefore gives
$$
d(z) = g(1) = g(0) + g'(0) + \int_0^1 (1 - t)g''(t) \, dt = \int_0^1 (1 - t)z^T D^2_{\mathbb{R}}d(tz)z \, dt.
$$
By \eqref{eq:d-bounds-on-BR}, we obtain
$
\frac{c_*}{2} |z|^2 \le d(z) \le \frac{C^*}{2} |z|^2$ for $z \in B_R.
$
Since \(K \subset B_r\) and \(C^* r^2 < c_* R^2 / 4\), we get 
\begin{equation}
\label{eq:sup-inf-inequality}
    \sup_K d \le \frac{C^* r^2}{2} < \frac{c_* R^2}{8} \le \inf_{B_R \setminus B_{R/2}} d.
\end{equation}
Choose \(C_0\) and \(\tau\) such that
$$
\frac{C^* r^2}{2} < C_0 < \frac{c_* R^2}{8}, \qquad 0 < \tau < \min \left\{ C_0 - \frac{C^* r^2}{2}, \frac{c_* R^2}{8} - C_0 \right\}.
$$
Choose an even function \(m \in C_c^\infty((-\tau, \tau))\) such that \(m \ge 0\) and \(\int_{\mathbb{R}} m(s) \, ds = 1\).
Define
$
l(t) := (|\cdot| * m)(t) = \int_{\mathbb{R}} |t - s| m(s) \, ds.
$
Thus, we have \(l \in C^\infty(\mathbb{R}), |l'| \leq 1, l'' \geq 0\) and \(l(t) = |t|\) for \(|t| \geq \tau.\) Define the regularized maximum
$$
\Phi := \frac{1}{2}(\varphi + \psi + C_0 + l(d - C_0)) \quad \text{on }B_R.
$$
Since $\varphi$ and $\psi$ are strictly plurisubharmonic,
$|l'|\leq 1$, and $l''\geq 0$, it follows that $\Phi$ is
strictly plurisubharmonic. Define
\begin{equation}
\label{eq:def-u}
    u := 
    \begin{cases} 
    \Phi - \varphi, & \text{on } B_R, \\ 
    0, & \text{on } X \setminus B_R. 
    \end{cases}
\end{equation}
By the definition of $\Phi$ and \eqref{eq:sup-inf-inequality}, \(\Phi = \varphi \text{ on } B_R \setminus B_{R/2}\) and hence \(u \in C^\infty(X, \mathbb{R})\). 
On \(B_R\), we have
$
\omega_u = \omega + \sqrt{-1} \partial \bar{\partial} (\Phi - \varphi) = \sqrt{-1} \partial \bar{\partial} \Phi > 0,
$
whereas on \(X \setminus B_R\) we have \(\omega_u = \omega > 0\). Consequently, \(u \in \mathcal{H}_\omega\).

\noindent \textbf{Part II\quad Verifying \(\nabla^2 K_\chi(u)(f, f) < 0.\)} 

By the definitions of $u$ , $f$ and Proposition \ref{prop:hessian-K}, we have
\begin{equation}
\label{eq:hessian-k-energy}
    \nabla^2 K_\chi(u)(f, f) = \frac{1}{V} \left( \int_{\mathcal{C}} |\bar{\partial}\nabla^{1,0}_\beta f|^2_\beta \beta^n + \int_{\mathcal{C}} \chi(\nabla^{1,0}_\beta f, \overline{\nabla^{1,0}_\beta f}) \beta^n \right).
\end{equation}
In coordinates \((\zeta, z^2, \dots, z^n)\)
$$
\beta := \sqrt{-1}a(x)d\zeta \wedge d\bar{\zeta} + \sqrt{-1}b \sum_{\mu=2}^n dz^\mu \wedge d\bar{z}^\mu \quad \text{on } \mathcal{C}.
$$
Then by the definition of $f$,
$$
\bar{\partial} \nabla^{1,0}_{\beta} f = \frac{1}{2} q' \theta \, d\bar{\zeta} \otimes \frac{\partial}{\partial \zeta} + q \sum_{\nu} \theta_{\bar{\nu}} \, d\bar{z}^{\nu} \otimes \frac{\partial}{\partial \zeta} + \frac{aq}{b} \sum_{\mu} \theta_{\bar{\mu}} \, d\bar{\zeta} \otimes \frac{\partial}{\partial z^{\mu}} + \frac{F}{b} \sum_{\mu,\nu} \theta_{\bar{\mu}\bar{\nu}} \, d\bar{z}^{\nu} \otimes \frac{\partial}{\partial z^{\mu}}.
$$
For a diagonal Hermitian metric with diagonal entries \(g_i\), a tensor \(T = T^i_{\bar{j}} d\bar{z}^j \otimes \partial_{z^i}\) has norm \(|T|^2_g = \sum_{i,j} \frac{g_i}{g_j} |T^i_{\bar{j}}|^2\). Consequently, 
\begin{equation}
\label{eq:norm-square-expansion}
    |\bar{\partial}\nabla^{1,0}_\beta f|^2_\beta = \frac{|q'|^2\theta^2}{4} + \frac{2aq^2}{b}\sum_\mu |\theta_{\bar{\mu}}|^2 + \frac{F^2}{b^2}\sum_{\mu,\nu} |\theta_{\bar{\mu}\bar{\nu}}|^2.
\end{equation}
The volume form of $\beta$ is
$$
\beta^n = n!ab^{n-1}(\sqrt{-1} d\zeta \wedge d\bar{\zeta}) \wedge \bigwedge_{\mu=2}^n (\sqrt{-1} dz^\mu \wedge d\bar{z}^\mu).
$$
Set
$$
d\Lambda := n!(\sqrt{-1} d\zeta \wedge d\bar{\zeta}) \wedge \bigwedge_{\mu=2}^n (\sqrt{-1} dz^\mu \wedge d\bar{z}^\mu),
$$
so that \(\beta^n = ab^{n-1} d\Lambda\). Combining \eqref{eq:norm-square-expansion} yields
\begin{equation}
\label{eq:norm-times-beta-n}
    |\bar{\partial}\nabla^{1,0}_\beta f|^2_\beta \beta^n = \left( \frac{ab^{n-1}|q'|^2\theta^2}{4} + 2a^2q^2b^{n-2}\sum_\mu |\theta_{\bar{\mu}}|^2 + aF^2b^{n-3}\sum_{\mu,\nu} |\theta_{\bar{\mu}\bar{\nu}}|^2 \right) d\Lambda.
\end{equation}
Since \(a = \varepsilon A\) on \(\operatorname{supp} q'\), we have \(a|q'|^2 = \varepsilon A|q'|^2\) throughout \(\mathcal{C}\). Moreover, by \(a \le A\), \(|q| \le 1\), and $|F| \le 4LA$,
$$
a^2 q^2 \le A^2, \qquad aF^2 \le A(4LA)^2 = 16L^2 A^3.
$$
Substituting these estimates into \eqref{eq:norm-times-beta-n} and integrating over \(\mathcal{C}\), we obtain
\begin{equation}
\label{eq:energy-estimate-C1}
    \int_{\mathcal{C}} |\bar{\partial}\nabla^{1,0}_{\beta} f|^2_{\beta} \beta^n \le C_1(\varepsilon A b^{n-1} + A^2 b^{n-2} + A^3 b^{n-3})
\end{equation}
Here, \(C_1 := \int_{\mathcal{C}} \left( \frac{1}{4}|q'|^2\theta^2 + 2 \sum_{\mu} |\theta_{\bar{\mu}}|^2 + 16L^2 \sum_{\mu,\nu} |\theta_{\bar{\mu}\bar{\nu}}|^2 \right) d\Lambda\). Since \(\mathcal{C}\), \(L\), \(q\), \(\theta\), and \(d\Lambda\) are fixed, and the integrand defining \(C_1\) is bounded on  \(\mathcal{C}\), the constant \(C_1\) is finite and independent of \(\varepsilon, A, b\). Next, let us estimate the other part of \eqref{eq:hessian-k-energy}. By definition,
$$
\chi(\nabla^{1,0}_{\beta} f, \overline{\nabla^{1,0}_{\beta} f}) = \chi_{\zeta\bar{\zeta}} q^2 \theta^2 + \frac{2Fq\theta}{b} \operatorname{Re} \sum_{\mu} \chi_{\zeta\bar{\mu}} \theta_{\mu} + \frac{F^2}{b^2} \sum_{\mu,\nu} \chi_{\mu\bar{\nu}} \theta_{\bar{\mu}} \theta_{\nu}.
$$
On 
$
P := (P'_+ \cup P'_-) \times (\mathbb{R}/2\pi\mathbb{Z}) \times B'_\rho,
$
we have \(a = A\), \(q^2 = 1\), and \(\theta = 1\), and hence \(\beta^n = Ab^{n-1} d\Lambda\). Moreover, by \eqref{eq:chi-bound-combined}, \(\chi_{\zeta\bar{\zeta}}q^2\theta^2 \le 0\) throughout \(\mathcal{C}\). Therefore,
$$
\begin{aligned}
\int_{\mathcal{C}} \chi_{\zeta\bar{\zeta}}q^2\theta^2 \beta^n &= \int_P \chi_{\zeta\bar{\zeta}}q^2\theta^2 \beta^n + \int_{\mathcal{C}\setminus P} \chi_{\zeta\bar{\zeta}}q^2\theta^2 \beta^n \\
&\le \int_P \chi_{\zeta\bar{\zeta}}q^2\theta^2 \beta^n = Ab^{n-1} \int_P \chi_{\zeta\bar{\zeta}} \, d\Lambda \le -\gamma Ab^{n-1} \int_P d\Lambda = -c_0 Ab^{n-1},
\end{aligned}
$$
where
$
c_0 := \gamma \int_P d\Lambda > 0.
$
Since \(\gamma\), \(P\), and \(d\Lambda\) are fixed, the constant \(c_0\) is independent of \(\varepsilon, A, b\). We next estimate the last two terms.
Using \(a \le A\), \(|q| \le 1\), \(0 \le \theta \le 1\), $|F| \le 4LA$ and \(\beta^n = ab^{n-1} d\Lambda\), we obtain
$$
\left| \int_{\mathcal{C}} \frac{2Fq\theta}{b} \operatorname{Re} \sum_{\mu} \chi_{\zeta\bar{\mu}} \theta_{\mu} \beta^n \right| \le 8LA^2 b^{n-2} \int_{\mathcal{C}} \sum_{\mu} |\chi_{\zeta\bar{\mu}}| |\theta_{\mu}| d\Lambda,
$$
and
$$
\left| \int_{\mathcal{C}} \frac{F^2}{b^2} \sum_{\mu,\nu} \chi_{\mu\bar{\nu}} \theta_{\bar{\mu}} \theta_{\nu} \beta^n \right| \le 16L^2A^3 b^{n-3} \int_{\mathcal{C}} \sum_{\mu,\nu} |\chi_{\mu\bar{\nu}}| |\theta_{\bar{\mu}}| |\theta_{\nu}| d\Lambda.
$$
Set
$$
C_2 := \int_{\mathcal{C}} \left( 8L \sum_{\mu} |\chi_{\zeta\bar{\mu}}| |\theta_{\mu}| + 16L^2 \sum_{\mu,\nu} |\chi_{\mu\bar{\nu}}| |\theta_{\bar{\mu}}| |\theta_{\nu}| \right) d\Lambda.
$$
Since the coefficients of \(\chi\) and the derivatives of \(\theta\) are bounded on  \(\mathcal{C}\), the constant \(C_2\) is finite and independent of \(\varepsilon, A, b\). Combining the preceding three estimates, we obtain
\begin{equation}
\label{eq:C2-estimate}
    \int_{\mathcal{C}} \chi(\nabla^{1,0}_\beta f, \overline{\nabla^{1,0}_\beta f}) \beta^n \le -c_0 A b^{n-1} + C_2 A^2 b^{n-2} + C_2 A^3 b^{n-3}.
\end{equation}
Substituting \eqref{eq:energy-estimate-C1} and \eqref{eq:C2-estimate} into the Hessian formula \eqref{eq:hessian-k-energy} gives
\[
V \nabla^2 K_\chi(u)(f, f) \le Ab^{n-1} \left[ -c_0 + C_1\varepsilon + (C_1+C_2)\frac{A}{b} + (C_1+C_2)\left( \frac{A}{b} \right)^2 \right].
\]
Therefore, we can choose \(\varepsilon\), \(A\), and \(b\) sufficiently small and appropriately such that 
$
\nabla^2 K_\chi(u)(f, f) < 0.
$
When \(n=1\), the same argument applies, where all the terms involving transverse variables disappear. 
\end{proof}

\section{Some applications}
\label{sec:app}
Throughout this section, we assume that \((X, \omega)\) is a compact K\"{a}hler manifold and \(\operatorname{Ric}(\omega) \ge \kappa\omega\) for some real number \(\kappa\). Then, we will use our main theorem to give a few applications. We hope that more applications can be found for non-smooth K\"ahler spaces in future research.

We set \(\chi = \operatorname{Ric}(\omega) - \kappa\omega\).
Then \(\chi \ge 0\), and \(\operatorname{Ric}(\omega) = \kappa\omega + \chi\).
The average twisted scalar curvature is
$$
\bar{S}_\chi := \frac{n}{V} \int_X (\operatorname{Ric}(\omega) - \chi) \wedge \omega^{n-1} = \frac{n}{V} \int_X \kappa\omega^n = n\kappa.
$$
For a smooth curve \([0,1] \ni t \mapsto u_t \in \mathcal{H}_\omega\) with \(u_0 = 0\), a direct calculation yields
$$
\left. \frac{d}{dt} K_\chi(u_t) \right|_{t=0} = \frac{1}{V} \int_X \dot{u}_0 (\bar{S}_\chi - S(\omega) + \operatorname{tr}_{\omega} \chi) \omega^n=0.
$$
This is zero because \(S(\omega) - \operatorname{tr}_\omega \chi = \operatorname{tr}_\omega(\operatorname{Ric}(\omega) - \chi) = n\kappa=\bar{S}_\chi.\)
Therefore, \(dK_\chi(0) = 0.\) Now, combining this with Theorem \ref{thm:main-1}, we know that
$$
F_\kappa(u) = K_\chi(u) \ge K_\chi(0) = 0, \qquad u \in \mathcal{H}_\omega.
$$
In fact, this inequality still holds on \(\mathcal{E}^1(X, \omega)\).
\begin{proposition}
\label{prop:fundamental-inequality}
Let \((X, \omega)\) be a compact K\"{a}hler manifold and \(\operatorname{Ric}(\omega) \ge \kappa\omega\), then
\begin{equation}
\label{eq:F_kappa_inequality}
    F_\kappa(u) = \operatorname{Ent}(u) - \kappa(I - J)(u) \geq 0, \qquad u \in \mathcal{E}^1(X, \omega).
\end{equation}
\end{proposition}
\begin{proof}
Fix \(u\in\mathcal E^1(X,\omega)\). Since \((I-J)(u)\) is finite, the inequality is immediate if \(\operatorname{Ent}(u)=+\infty\). Suppose now that \(\operatorname{Ent}(u)<+\infty\). By \cite[Theorem~3.2]{BDL17}, we can choose \(u_j\in\mathcal H_\omega\) such that \(d_1(u_j,u)\to0\) and \(\operatorname{Ent}(u_j)\to\operatorname{Ent}(u)\). Since \(I-J\) is \(d_1\)-continuous \cite{BDL17}, we also have \((I-J)(u_j)\to(I-J)(u)\). Passing to the limit in the smooth inequality \(\operatorname{Ent}(u_j)\ge\kappa(I-J)(u_j)\) gives \(\operatorname{Ent}(u)\ge\kappa(I-J)(u)\), as claimed.
\end{proof}
Let \(\Omega \subset X\) be a Borel set with \(0 < |\Omega| \le V\), where
$
|\Omega| := \int_\Omega \omega^n.
$
Set $f_\Omega:=\frac{V}{|\Omega|}\mathbf{1}_\Omega$.
Then $f_\Omega\in L^\infty(X)$ and satisfies
$\int_X f_\Omega\omega^n=V$. By the \(L^p\) theory for the complex Monge--Amp\`{e}re equation \cite{Kol98}, there is a unique bounded solution of
\begin{equation}
\label{eq:complex-monge-ampere}
    \omega_{u_\Omega}^n = f_\Omega \omega^n, \qquad \sup_X u_\Omega = 0.
\end{equation}
Since \(\omega_{u_\Omega}^n\) is supported on \(\Omega\),
$$
\operatorname{Ent}(u_\Omega)= \frac{1}{V} \int_X \log f_\Omega \, f_\Omega \omega^n = \frac{1}{V} \int_\Omega \log \left( \frac{V}{|\Omega|} \right) \frac{V}{|\Omega|} \omega^n = \log \frac{V}{|\Omega|}.
$$
By \eqref{eq:F_kappa_inequality}, we have
$
F_\kappa(u_\Omega)=\log \frac{V}{|\Omega|}-\kappa(I - J)(u_\Omega) \geq 0.
$
Therefore,
\begin{equation}
\label{eq:omega_exp_inequality}
    |\Omega| \exp [ \kappa (I - J)(u_\Omega) ]=V\exp [ -F_\kappa(u_\Omega) ]\le V.
\end{equation}
\begin{lemma}
\label{lem:I-J-formula}
For every positive-volume Borel set \(\Omega\),
\begin{equation}
\label{eq:I-J-formula}
    (I - J)(u_\Omega) = \sup_{v \in \mathcal{E}^1(X, \omega)} \left( E(v) - \frac{1}{|\Omega|} \int_\Omega v \, \omega^n \right). 
\end{equation}
\end{lemma}
\begin{proof}
By \cite[Lemma~4.6]{BDL17}, we know for any  \(u,v \in \mathcal{E}^1(X,\omega)\), we have
$
E(v) \le E(u) + \frac{1}{V} \int_X (v - u)\omega_u^n.
$
Apply this with \(u = u_\Omega\) and use equation \eqref{eq:complex-monge-ampere}:
$$
E(v) - \frac{1}{|\Omega|} \int_\Omega v \, \omega^n \le E(u_\Omega) - \frac{1}{|\Omega|} \int_\Omega u_\Omega \omega^n.
$$
The right-hand side is
$
E(u_\Omega) - \frac{1}{V} \int_X u_\Omega \omega_{u_\Omega}^n = (I - J)(u_\Omega)
$
by definition of $I$ and $J$. Equality occurs at \(v = u_\Omega\).
\end{proof}
\begin{proposition}
\label{prop:volume-energy}
If \(\operatorname{Ric}(\omega) \ge \kappa\omega\) and $\kappa \ge 0$, then for every \(v \in \mathcal{E}^1(X, \omega)\) and every positive-volume Borel set \(\Omega\), we have
\begin{equation}
\label{eq:volume-energy-inequality}
    |\Omega| \exp \left[ \kappa E(v) - \frac{\kappa}{|\Omega|} \int_\Omega v \, \omega^n \right]  \le V. 
\end{equation}
\end{proposition}

\begin{proof}
Combine equations \eqref{eq:omega_exp_inequality} and \eqref{eq:I-J-formula} and use \(\kappa \ge 0\).
\end{proof}
\begin{definition}
\label{def:energy-capacity}
For a Borel set \(\Omega \subset X\) , define the Monge-Amp\`{e}re energy capacity of \(\Omega\) by
$$
\operatorname{Cap}_\omega^E(\Omega) := \sup_{v \in \mathcal{E}^1(X, \omega)} \left( E(v) - \operatorname{ess\,sup}_\Omega v \right), 
$$
where the essential supremum is taken with respect to \(\omega^n\) restricted to \(\Omega\).
\end{definition}
We have the following comparison theorem between this capacity and the usual volume.
\begin{theorem}
\label{thm:volume-capacity-comparison}
If \(\operatorname{Ric}(\omega) \ge \kappa\omega\) and $\kappa \ge 0$, then for every  Borel set \(\Omega \subset X\), we have
$$
|\Omega| \le V \exp \left[ -\kappa \operatorname{Cap}_\omega^E(\Omega)  \right].
$$
\end{theorem}
\begin{proof}
For every \(v \in \mathcal{E}^1(X, \omega)\), \(\frac{1}{|\Omega|} \int_\Omega v \, \omega^n \le \operatorname{ess\,sup}_\Omega v\). Apply equation \eqref{eq:volume-energy-inequality} and take the supremum over \(v\).
\end{proof}

Consequently, we obtain a Moser--Trudinger inequality with precise constants.
\begin{corollary}
\label{cor:exponential-integral}
Suppose that \(\operatorname{Ric}(\omega) \ge \kappa\omega\) and $\kappa > 0$. Let \(v \in \mathcal{E}^1(X, \omega)\) be normalized by \(\sup_X v = 0\). If \(0 < q < \kappa\), then
\begin{equation}
\label{eq:exp_integral_bound}
    \int_X e^{-qv} \omega^n \le V + \frac{qV}{\kappa - q} e^{-\kappa E(v)} \le \frac{\kappa V}{\kappa - q} e^{-\kappa E(v)}.
\end{equation}
\end{corollary}
\begin{proof}
Since \(v \le 0\), the co-area formula and the change of variables \(t = e^{qs}\) give
$$
\int_X e^{-qv}\omega^n = V + \int_1^\infty |\{e^{-qv} > t\}| \, dt= V + q\int_0^\infty e^{qs}|\{v < -s\}| \, ds.
$$
Theorem \ref{thm:volume-capacity-comparison} gives \(|\{v < -s\}| \le V e^{-\kappa(s+E(v))}\). Consequently,
$$
\int_X e^{-qv}\omega^n \le V + qV e^{-\kappa E(v)} \int_0^\infty e^{-(\kappa-q)s} \, ds = V + \frac{qV}{\kappa-q} e^{-\kappa E(v)}.
$$
Finally, \(E(v) \le \sup_X v = 0\), so \(e^{-\kappa E(v)} \ge 1\); this proves the second inequality in \eqref{eq:exp_integral_bound}.
\end{proof}

We also obtain a Brunn--Minkowski type inequality in K\"ahler geometry.
\begin{proposition}
\label{prop:volume-interpolation}
Suppose that \(\operatorname{Ric}(\omega) \ge \kappa\omega\) for some real number \(\kappa\). Let \(\Omega_0, \Omega_1\subset X\) be Borel sets with \(|\Omega_i| > 0\), and let \(u_i \in \mathcal{E}^1\) be the unique solution of equation \eqref{eq:complex-monge-ampere} corresponding to \(\Omega = \Omega_i\), \(i = 0, 1\). Let
$
[0, 1] \ni t \longmapsto u_t \in \mathcal{E}^1(X, \omega)
$
be the finite energy geodesic joining \(u_0\) and \(u_1\). Then \(u_t\) has finite entropy for every \(t \in [0, 1]\). If \(\Omega_t\) is a Borel set satisfying
$
\int_{\Omega_t} \omega_{u_t}^n = V,
$
then
\begin{equation}
\label{eq:volume_interpolation_bound}
    |\Omega_t| \ge |\Omega_0|^{1-t}|\Omega_1|^t e^{\kappa D_t},
\end{equation}
where \(D_t := (1 - t)(I - J)(u_0) + t(I - J)(u_1) - (I - J)(u_t) \ge 0.\) Moreover, equality holds in\eqref{eq:volume_interpolation_bound} if and only if 
$$
\omega_{u_t}^n = \frac{V}{|\Omega_t|} \mathbf{1}_{\Omega_t} \omega^n \qquad \text{and} \qquad F_\kappa(u_t) = (1 - t)F_\kappa(u_0) + tF_\kappa(u_1) 
$$
\end{proposition}
\begin{proof}
Since $\operatorname{Ent}(u_i)<+\infty$ for $i=0,1$, we have
$F_\kappa(u_i)<+\infty$. By the geodesic convexity of $F_\kappa$,
\[
F_\kappa(u_t)\leq (1-t)F_\kappa(u_0)+tF_\kappa(u_1)<+\infty .
\]
Since $(I-J)(u_t)$ is finite, it follows that
\[
\operatorname{Ent}(u_t)
=F_\kappa(u_t)+\kappa(I-J)(u_t)<+\infty .
\]
Since
\(
\int_{\Omega_t}\omega_{u_t}^n=V=\int_X\omega_{u_t}^n,
\)
Jensen's
inequality gives
\[
\operatorname{Ent}(u_t)
=\frac1V\int_{\Omega_t}
\log\left(\frac{\omega_{u_t}^n}{\omega^n}\right)\omega_{u_t}^n
\geq \log\frac{V}{|\Omega_t|}.
\]
Equality holds if and only if
\[
\omega_{u_t}^n=\frac{V}{|\Omega_t|}\mathbf 1_{\Omega_t}\omega^n.
\]
For $i=0,1$, equation \eqref{eq:complex-monge-ampere} gives
\[
\operatorname{Ent}(u_i)=\log\frac{V}{|\Omega_i|}.
\]
Hence
\[
F_\kappa(u_i)
=\log\frac{V}{|\Omega_i|}
-\kappa(I-J)(u_i).
\]
Using the convexity of $F_\kappa$ and the preceding entropy estimate, we obtain
\[
\begin{aligned}
\log\frac{V}{|\Omega_t|}
-\kappa(I-J)(u_t)
&\leq F_\kappa(u_t)\\
&\leq (1-t)F_\kappa(u_0)+tF_\kappa(u_1)\\
&=\log\frac{V}{|\Omega_0|^{1-t}|\Omega_1|^t}
-\kappa\bigl((1-t)(I-J)(u_0)+t(I-J)(u_1)\bigr).
\end{aligned}
\]
Therefore,
\[
\log\frac{|\Omega_t|}
{|\Omega_0|^{1-t}|\Omega_1|^t}
\geq
\kappa\Bigl((1-t)(I-J)(u_0)+t(I-J)(u_1)-(I-J)(u_t)\Bigr)
=\kappa D_t.
\]
Exponentiating yields
\[
|\Omega_t|
\geq |\Omega_0|^{1-t}|\Omega_1|^t e^{\kappa D_t}.
\]
By \cite{BDL17}, we know the function \(t \mapsto (I - J)(u_t)\) is convex. Consequently, $D_t \ge 0$. Finally, equality holds in this inequality if and only if equality holds
in both inequalities
\[
\log\frac{V}{|\Omega_t|}-\kappa(I-J)(u_t)
\leq F_\kappa(u_t)
\]
and
\[
F_\kappa(u_t)
\leq (1-t)F_\kappa(u_0)+tF_\kappa(u_1).
\]
The first equality is equivalent to
\[
\omega_{u_t}^n=\frac{V}{|\Omega_t|}\mathbf 1_{\Omega_t}\omega^n,
\]
while the second is equivalent to
\[
F_\kappa(u_t)
=(1-t)F_\kappa(u_0)+tF_\kappa(u_1).
\]
Thus equality in \eqref{eq:volume_interpolation_bound} holds if and only if both stated conditions
are satisfied.
\end{proof}

\end{document}